\documentclass[12pt]{article}
\usepackage[utf8]{inputenc}
\usepackage{amsmath, amssymb, amsthm}

\usepackage{comment}
\usepackage{tabularx}
\usepackage{enumerate,float,subcaption,multirow}
\usepackage[dvipsnames]{xcolor}
\usepackage{hyperref,tikz, tikzpagenodes}
\hypersetup{colorlinks = true, citecolor = black, linkcolor = NavyBlue, urlcolor = NavyBlue}
\usetikzlibrary{through,intersections}
\usepackage{algpseudocode,algorithm}
\usepackage[sorting=nyt,sortcites=true,maxbibnames=9,autopunct=true,autolang=hyphen,hyperref=true,abbreviate=false, backend=biber,giveninits=true,doi=false,url=false]{biblatex}
\renewbibmacro{in:}{} 
\DeclareFieldFormat{journaltitle}{{#1}} 
\DeclareFieldFormat{booktitle}{{#1}} 
\DeclareFieldFormat[article,incollection,inproceedings,thesis]{title}{\mkbibemph{#1}} 
\DeclareFieldFormat{pages}{#1} 
\usepackage{mathrsfs}
\usepackage{tikz-cd}
\usepackage{cleveref}

\colorlet{ss}{black!20}
\colorlet{sslabel}{black!50}
\colorlet{backline}{black!10}

\newtheorem{theorem}{Theorem}
\newtheorem{corollary}[theorem]{Corollary}
\newtheorem{lemma}[theorem]{Lemma}
\newtheorem{example}[theorem]{Example}

\newtheorem{remark}[theorem]{Remark}

\usepackage[left=30mm,right=30mm,top=20mm,bottom=20mm]{geometry}

\def\0{{\bf 0}}
\def\1{{\bf 1}}

\newcommand{\erase}[2][says]{}
\makeatletter
\newcommand{\rref}[2]{\hyperref[#2]{{#1}~\ref*{#2}}}
\makeatother

\usepackage{hyperref}
\usepackage{url}
\usepackage{xcolor}

\DeclareMathOperator{\id}{Id}

\usepackage{bbm}
\usepackage{enumitem}

\usepackage{comment}

\theoremstyle{plain}
\newtheorem*{theorem*}{Theorem}
\newtheorem{proposition}[theorem]{Proposition}
\theoremstyle{definition}

\usepackage{tikz,subcaption} \usetikzlibrary{arrows.meta}

\usepackage{booktabs}   

\usepackage{microtype}

\title{An Alon-Boppana bound and degree bounds for the non-backtracking Laplacian}

\author{Aida Abiad\thanks{\texttt{a.abiad.monge@tue.nl}, Eindhoven University of Technology, Eindhoven, The Netherlands; Vrije Universiteit Brussel, Brussels, Belgium}
\and Raffaella Mulas\thanks{\texttt{r.mulas@vu.nl}, Vrije Universiteit Amsterdam, Amsterdam, The Netherlands}
\and Leo Torres\thanks{\texttt{leo@leotrs.com}, Independent researcher, Leipzig, Germany}}

\date{}

\begin{document}

\maketitle

\begin{abstract}
The non-backtracking Laplacian of a graph is the random-walk Laplacian of its non-backtracking graph, and it can therefore be seen as the non-backtracking analogue of the normalized Laplacian investigated by Chung. For a simple graph $G$ on $N$ nodes, with minimum degree $\delta\geq 2$ and maximum degree $\Delta$, we prove an Alon--Boppana bound for the non-backtracking Laplacian of $G$: at least $N$ of its eigenvalues lie at distance at least $1/\sqrt{\Delta-1}$ from $1$, and the constant $1/\sqrt{\Delta-1}$ is optimal. We also show that the distance of its spectrum from $1$ lies between the minimum and the maximum of $1/\sqrt{(\deg v-1)(\deg u-1)}$ over all edges $\{v,u\}$ of $G$. This refines the previous lower bound $1/(\Delta-1)$, and it proves a conjecture by Mulas, Zhang and Zucal stating that this distance is at most $1/(\delta-1)$. Finally, we show how certain subgraphs produce explicit eigenvalues that depend on the vertex degrees, and we use this result to characterize the graphs for which the distance of the spectrum from $1$ equals $1/(\Delta-1)$.

\vspace{0.2cm}

\vspace{0.2cm}

\end{abstract}

\section{Introduction}
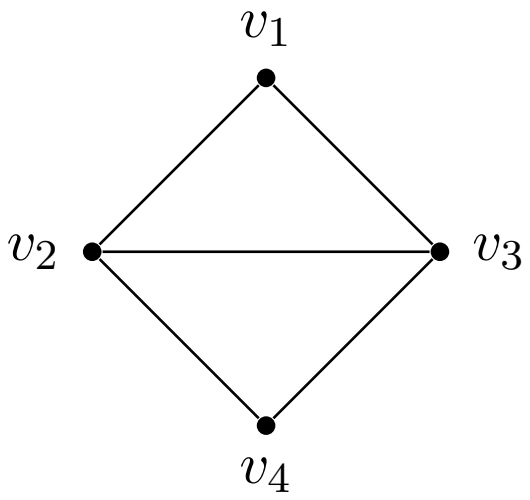
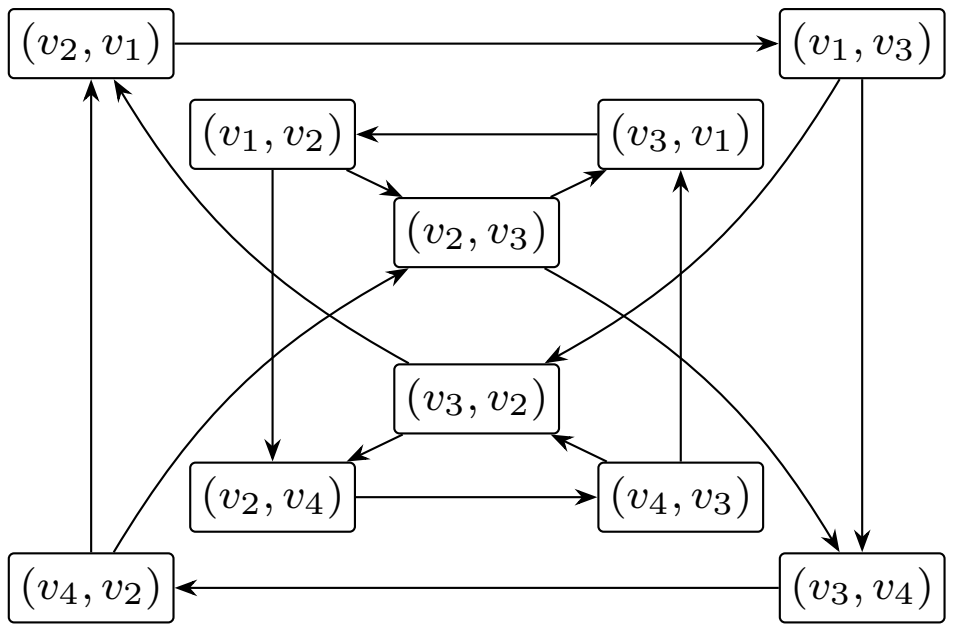
\begin{figure}[htbp]
\centering
\begin{subfigure}[b]{0.30\textwidth}
\centering
\begin{tikzpicture}[nbvertex/.style={circle,fill=black,inner sep=0pt,minimum size=3.5pt},nbedge/.style={line width=0.5pt}]
\path[use as bounding box] (-1.55,-2.45) rectangle (1.55,2.45);
\node[nbvertex,label={[font=\small]above:$v_{1}$}] (v1) at (0,1.15) {};
\node[nbvertex,label={[font=\small]below:$v_{4}$}] (v4) at (0,-1.15) {};
\node[nbvertex,label={[font=\small]left:$v_{2}$}] (v2) at (-1.15,0) {};
\node[nbvertex,label={[font=\small]right:$v_{3}$}] (v3) at (1.15,0) {};
\draw[nbedge] (v1)--(v3);
\draw[nbedge] (v3)--(v4);
\draw[nbedge] (v4)--(v2);
\draw[nbedge] (v2)--(v1);
\draw[nbedge] (v2)--(v3);
\end{tikzpicture}
\caption{The graph $G$.}\label{fig:nb-a}
\end{subfigure}\hfill
\begin{subfigure}[b]{0.66\textwidth}
\centering
\begin{tikzpicture}[nbnode/.style={draw,rounded corners=1pt,fill=white,inner sep=2pt,minimum height=13pt,font=\scriptsize},nbarrow/.style={-{Stealth[length=1.5mm,width=1.1mm]},line width=0.4pt}]
\path[use as bounding box] (-3.2,-2.45) rectangle (3.2,2.45);
\node[nbnode] (x1) at (2.55,1.8) {$(v_{1},v_{3})$};
\node[nbnode] (x2) at (2.55,-1.8) {$(v_{3},v_{4})$};
\node[nbnode] (x3) at (-2.55,-1.8) {$(v_{4},v_{2})$};
\node[nbnode] (x4) at (-2.55,1.8) {$(v_{2},v_{1})$};
\node[nbnode] (x6) at (1.35,1.2) {$(v_{3},v_{1})$};
\node[nbnode] (x9) at (-1.35,1.2) {$(v_{1},v_{2})$};
\node[nbnode] (x8) at (-1.35,-1.2) {$(v_{2},v_{4})$};
\node[nbnode] (x7) at (1.35,-1.2) {$(v_{4},v_{3})$};
\node[nbnode] (x5) at (0,0.55) {$(v_{2},v_{3})$};
\node[nbnode] (x10) at (0,-0.55) {$(v_{3},v_{2})$};

\draw[nbarrow] (x3) to[bend left=15] (x5);
\draw[nbarrow] (x5) to[bend left=15] (x2);
\draw[nbarrow] (x1) to[bend left=15] (x10);
\draw[nbarrow] (x10) to[bend left=15] (x4);
\draw[nbarrow] (x4)--(x1);
\draw[nbarrow] (x1)--(x2);
\draw[nbarrow] (x2)--(x3);
\draw[nbarrow] (x3)--(x4);
\draw[nbarrow] (x6)--(x9);
\draw[nbarrow] (x9)--(x8);
\draw[nbarrow] (x8)--(x7);
\draw[nbarrow] (x7)--(x6);
\draw[nbarrow] (x9)--(x5);
\draw[nbarrow] (x5)--(x6);
\draw[nbarrow] (x7)--(x10);
\draw[nbarrow] (x10)--(x8);
\end{tikzpicture}
\caption{The non-backtracking graph $\mathcal{NB}(G)$.}\label{fig:nb-b}
\end{subfigure}
\caption{The nodes of $\mathcal{NB}(G)$ are the oriented edges of $G$, and there is a directed edge from $(v_i,v_j)$ to $(v_j,v_k)$ if and only if $k\neq i$.}
\label{fig:nbgraph}
\end{figure}

Let $G=(V,E)$ be a simple graph on $N$ nodes and $M$ edges, with minimum degree $\delta\geq 2$, and let
\[
    \mathcal{V}:=\{(v,u):v\sim u\}
\]
be the set of \emph{oriented edges} of $G$. The \textit{non-backtracking graph} of $G$ (Figure \ref{fig:nbgraph}), denoted by $\mathcal{NB}(G)$, is the directed graph $(\mathcal{V},\mathcal{E})$ whose directed edges are defined by the condition
$$
((v,u),(w,z))\in \mathcal{E}  \iff   u=w \text{ and }z\neq v,
$$
for $(v,u),(w,z)\in\mathcal V$. Since the out-degree of $(v,u)$ as a vertex of $\mathcal{NB}(G)$ is $\deg u-1$, where $\deg u$ is the degree of $u$ in $G$, the assumption $\delta\geq 2$ ensures that $\mathcal{NB}(G)$ has no vertices of out-degree zero. The idea behind this construction is that walks on $\mathcal{NB}(G)$ correspond to \emph{non-backtracking walks} on $G$, that is, walks that never immediately return along the edge they have just traversed.

Let $\mathcal A$ and $\mathcal D$ be the adjacency matrix and the diagonal out-degree matrix of $\mathcal{NB}(G)$, respectively. The \textit{non-backtracking matrix} of $G$ is $\mathcal{A}^\top$, the \textit{non-backtracking transition matrix} of $G$ is $\mathcal T:=\mathcal D^{-1}\mathcal A$, and the \textit{non-backtracking Laplacian} of $G$ is
\[
    \mathcal L:=\id-\mathcal T
    =\id-\mathcal D^{-1}\mathcal A.
\]
In other words, $\mathcal{L}$ is the random-walk Laplacian of the directed graph
$\mathcal{NB}(G)$.

The non-backtracking matrix was introduced by Hashimoto in 1989 in the study of graph zeta functions \cite{hashimoto1989zeta}, and its spectral properties have since become an important topic in algebraic graph theory \cite{terras2010zeta,bass1992ihara,cooper2009}. Non-backtracking operators have also found applications in the study of Ramanujan graphings \cite{backhausz2015ramanujan}, epidemic spreading \cite{shrestha2015message,castellano2018relevance}, community detection \cite{krzakala2013spectral,bordenave2018nonbacktracking}, and centrality measures \cite{martin2014localization,torres2021nonbacktracking}. Further results on their spectra and applications can be found in \cite{torres2019non,coste2021eigenvalues,glover2021some,pastor2020localization,Arrigo1,Arrigo2,Gronford1,Mellor1,bolla2025non}.

The non-backtracking Laplacian was introduced more recently by Jost, Mulas and Torres \cite{JMT2023}, with the aim of translating Chung's normalized Laplacian \cite{chung} to the non-backtracking setting. Its spectral properties were further investigated in \cite{MZZ,MulasTorres26}, connections with graph colorings were studied in \cite{maximal-colouring}, and it has been applied to vertex clustering in \cite{bolla2025non,bolla2025clustering}. Moreover, a generalization to hypergraphs was proposed in \cite{NBhypergraphs}.

Let $\tau_1,\ldots,\tau_{2M}$ be the eigenvalues of $\mathcal{T}$, counted with algebraic multiplicity and ordered so that 
$$|\tau_1|\le\cdots\le|\tau_{2M}|.$$ Since $\mathcal{L}=\id-\mathcal{T}$, the eigenvalues of $\mathcal{L}$ are $$1-\tau_1,\ldots,1-\tau_{2M},$$  and in particular $|\tau_1|$ is the distance of the spectrum of $\mathcal{L}$ from $1$, which we call the \emph{spectral gap from $1$} of $\mathcal{L}$.

Let $\Delta$ be the largest vertex degree of $G$. In \cite[Theorem 4.1]{JMT2023} it is shown that 
\begin{equation}\label{eq:lower-epsilon}
    |\tau_1|
    \geq \frac{1}{\Delta-1},
\end{equation}
and equality holds for regular graphs. Moreover, in \cite[Theorem 5.1]{MZZ}, taking $k=1$, it is shown that
\begin{equation}
    |\tau_1|
    \leq
    \left(\prod_{v\in V}(\deg v-1)^{\deg v-1}\right)^{-\frac{1}{2M-1}}
    \leq |\tau_{2M-1}|,
\end{equation}
and both inequalities are attained by cycle graphs. Furthermore, in \cite[Conjecture 5.3]{MZZ} it is conjectured that
\begin{equation}\label{eq:conjecture5.3}
    |\tau_1|\leq \frac{1}{\delta-1}.
\end{equation}

Here we establish several results that relate the distances of the eigenvalues of $\mathcal L$ from $1$ to the vertex degrees of $G$. The first one is a finite Alon--Boppana bound for the non-backtracking Laplacian, which we prove in Section~\ref{section:AB}. In Proposition~\ref{prop:sharpAB}, we also prove that the constant in this bound is optimal.

\begin{theorem}\label{thm:AB} At least $N$ eigenvalues $\lambda$ of $\mathcal{L}$, counted with algebraic multiplicity, satisfy
\[
    |1-\lambda|\geq \frac{1}{\sqrt{\Delta-1}}.
\]
Equivalently,
\[
    |\tau_j|\geq \frac{1}{\sqrt{\Delta-1}}
    \qquad \text{for }j=2M-N+1,\ldots,2M.
\]
\end{theorem}

The classical Alon--Boppana theorem states that, for fixed $d$, the second-largest adjacency eigenvalue of a $d$-regular graph on $N$ nodes is at least $2\sqrt{d-1}-o_N(1)$ \cite{Alon}, and Theorem~\ref{thm:AB} can be seen as an analogue of this result for the non-backtracking Laplacian. For regular graphs, Theorem \ref{thm:AB} follows directly from the Ihara--Bass formula, as we explain in Remark~\ref{rem:comparison}, where we also discuss the Alon--Boppana bound for the non-backtracking matrix of irregular graphs proved by McKenzie \cite{McKenzie}. To the best of our knowledge, the extension of Theorem~\ref{thm:AB} to arbitrary irregular graphs is new.

The next result refines the lower bound for $|\tau_1|$ in \eqref{eq:lower-epsilon} and implies the conjectured upper bound in \eqref{eq:conjecture5.3}. We prove it in Section~\ref{section:gap1}.

\begin{theorem}\label{thm:gap}
    The spectral gap from $1$ of $\mathcal{L}$ satisfies
\[
    \min_{v\sim u}
    \frac{1}{\sqrt{(\deg v-1)(\deg u-1)}}
    \leq |\tau_1| \leq
    \max_{v\sim u}
    \frac{1}{\sqrt{(\deg v-1)(\deg u-1)}}.
\]
\end{theorem}

In particular, the upper bound in Theorem~\ref{thm:gap} proves \cite[Conjecture~5.3]{MZZ}. A proof of this conjecture, together with a Lean formalization, has also been announced in~\cite{trureturingNBGap}.

In Section~\ref{section:subgraphs}, we show that every subgraph of $G$ along whose edges $\{v,u\}$ the product $(\deg v-1)(\deg u-1)$ is constant can produce the eigenvalues
\[
1\pm\frac{1}{\sqrt{(\deg v-1)(\deg u-1)}}
\]
of $\mathcal L$, and we bound their geometric multiplicities from below in terms of the numbers of vertices, edges and connected components of the subgraph (Theorem~\ref{thm:subgraph}). This extends the construction of eigenfunctions for regular cycles in \cite[Theorem 5.4]{JMT2023}. As an application, we characterize the graphs for which the lower bound in Theorem~\ref{thm:gap} is attained (Proposition~\ref{prop:equality}). As a consequence, if $V_\Delta$ denotes the set of vertices of degree $\Delta$ and $G[V_\Delta]$ denotes the subgraph of $G$ induced by $V_\Delta$, we obtain the following characterization of equality in \eqref{eq:lower-epsilon} (Corollary~\ref{cor:equality-Delta}), which completes the discussion in \cite[Section 4]{JMT2023}:
\[
|\tau_1|=\frac{1}{\Delta-1}\qquad\Longleftrightarrow\qquad G[V_\Delta]\text{ contains a cycle}.
\]

Our main tool is the indefinite linear algebra developed in \cite{MulasTorres26}: the matrix $\mathcal T$ is self-adjoint with respect to the indefinite inner product $(\mathbf x,\mathbf y)\mapsto\mathbf x^*H\mathbf y$, where the matrix $H$ is defined in Section \ref{section:preliminaries}. We combine this with the identity $\mathcal T^\top\mathcal T=H^2$ to prove Theorem~\ref{thm:AB}, and with a signature estimate from \cite{MulasTorres26} to prove the upper bound in Theorem~\ref{thm:gap}. For regular graphs, Theorem~\ref{thm:AB} can also be obtained from the Ihara--Bass formula (Remark~\ref{rem:comparison}), while for irregular graphs the indefinite inner product takes its place. The eigenvalues in Section~\ref{section:subgraphs} come from explicit eigenfunctions, which extend the constructions in \cite{JMT2023,TorresUnitary}.


\subsection*{Structure of the paper}

The paper is structured as follows. In Section~\ref{section:preliminaries}, we fix the notation and establish a preliminary lemma that is used throughout the paper. In Section~\ref{section:AB}, we prove Theorem~\ref{thm:AB} and the optimality of its constant, and we compare it with related bounds. In Section~\ref{section:gap1}, we prove Theorem~\ref{thm:gap}. Finally, in Section~\ref{section:subgraphs}, we study the eigenvalues produced by subgraphs, and we characterize equality in the lower bound of Theorem~\ref{thm:gap}.

\section{Notation and preliminaries}\label{section:preliminaries}

Throughout the paper, we fix a simple graph $G=(V,E)$ on $N$ nodes and $M$ edges, with minimum degree $\delta\geq 2$ and maximum degree $\Delta$, and we let $\mathcal{NB}(G)=(\mathcal V,\mathcal E)$ be the non-backtracking graph of $G$. For an oriented edge $e=(v,u)\in\mathcal V$, we let $e^{-1}:=(u,v)$ be its inverse, and we label the oriented edges as $e_1,\ldots,e_{2M}$ in such a way that
\[
e_{M+i}=e_i^{-1}\qquad\text{for }i=1,\ldots,M.
\]
Moreover, we identify each vector in $\mathbb C^{2M}$ with a function $f\colon\mathcal V\to\mathbb C$, by letting its $i$-th entry be $f(e_i)$. In these terms, since $\mathcal T=\mathcal D^{-1}\mathcal A$ and the out-degree of $(v,u)$ is $\deg u-1$, the non-backtracking transition matrix acts as
\begin{equation}\label{eq:Tf}
(\mathcal Tf)(v,u)=\frac{1}{\deg u-1}\sum_{\substack{w\sim u\\ w\neq v}}f(u,w)\qquad\text{for every }(v,u)\in\mathcal V.
\end{equation}
For each $v\in V$, we also let $q_v:=\deg v-1$, and we let $Q$ be the diagonal in-degree matrix of $\mathcal{NB}(G)$. Since the in-degree of $(v,u)$ as a vertex of $\mathcal{NB}(G)$ is $q_v$, we have that 
\begin{equation}\label{eq:defQ}Q_{(v,u),(v,u)}=q_v \qquad \text{for every }(v,u)\in\mathcal V.\end{equation}

Furthermore, as in \cite{JMT2023}, we let $P$ be the $2M\times 2M$ matrix
\[
P:=\begin{pmatrix}\mathbf 0&\id\\ \id& \mathbf 0\end{pmatrix},
\]
where each block has size $M\times M$. Then,
\[
(Pf)(e)=f(e^{-1})\qquad\text{for every }f\colon\mathcal V\to\mathbb C\text{ and }e\in\mathcal V.
\]
Moreover, $P$ is real symmetric and $P^2=\id$. As in \cite{MulasTorres26}, we also let $H:=P\mathcal T$.

Finally, as in \cite{MulasTorres26}, for a Hermitian matrix $K$, we let $n_+(K)$ and $n_-(K)$ denote the numbers of positive and negative eigenvalues of $K$, respectively, counted with multiplicity, and we let $\operatorname{sig}(K):=n_+(K)-n_-(K)$ be its signature. For a real square matrix $R$, we let $n_>(R)$ denote the number of positive real eigenvalues of $R$, counted with algebraic multiplicity.

The following lemma, which is based on \cite[Section 2]{MulasTorres26}, is needed throughout the paper.

\begin{lemma}\label{lem:blocks}
The matrix $H$ is real symmetric. If we order the oriented edges according to their initial vertex, then
\begin{equation}\label{eq:blocks}
H=\bigoplus_{v\in V}H_v,\qquad H_v=\frac{1}{\deg v-1}\left(J_{\deg v}-\id\right),
\end{equation}
where $J_{\deg v}$ denotes the $\deg v\times\deg v$ matrix whose entries are all equal to $1$. In particular, the eigenvalues of $H$ are $1$, with multiplicity $N$, and $-\frac{1}{\deg v-1}$, with multiplicity $\deg v-1$, for each $v\in V$. Moreover,
\begin{equation}\label{eq:identities}
\mathcal T^\top H=H\mathcal T\qquad\text{and}\qquad\mathcal T^\top\mathcal T=H^2.
\end{equation}
\end{lemma}
 
\begin{proof}
The block structure \eqref{eq:blocks} and the eigenvalues of $H$ are given in the proof of \cite[Lemma 2.1]{MulasTorres26}, and the identity $\mathcal T^\top H=H\mathcal T$ is equivalent to \cite[Equation (4)]{MulasTorres26}, since $\mathcal L=\id-\mathcal T$. Finally, since $P^2=\id$ and both $P$ and $H$ are symmetric, we have that $\mathcal T=PH$ and $\mathcal T^\top=HP$, and therefore $\mathcal T^\top\mathcal T=HP^2H=H^2$.
\end{proof}

\section{Alon--Boppana bound}\label{section:AB}

In this section, we recall and prove Theorem~\ref{thm:AB}, which is an Alon--Boppana type bound for the non-backtracking Laplacian. We then prove the sharpness of the constant $1/\sqrt{\Delta-1}$ in this bound (Proposition~\ref{prop:sharpAB}), and we compare Theorem~\ref{thm:AB} with the case of regular graphs and with the Alon--Boppana bound for the non-backtracking matrix proved by McKenzie \cite{McKenzie} (Remark~\ref{rem:comparison}).

\begin{theorem*}[Theorem~\ref{thm:AB}]  At least $N$ eigenvalues $\lambda$ of $\mathcal{L}$, counted with algebraic multiplicity, satisfy
\[
    |1-\lambda|\geq \frac{1}{\sqrt{\Delta-1}}.
\]
Equivalently,
\[
    |\tau_j|\geq \frac{1}{\sqrt{\Delta-1}}
    \qquad \text{for }j=2M-N+1,\ldots,2M.
\]\end{theorem*}

 \begin{proof}
By \eqref{eq:identities}, since $\mathcal T$ and $H$ are real, for all $\mathbf x,\mathbf y\in\mathbb C^{2M}$ we have
\begin{equation}\label{eq:real}
\mathbf x^*H\mathcal T\mathbf y=\mathbf x^*\mathcal T^\top H\mathbf y=(\mathcal T\mathbf x)^*H\mathbf y\qquad\text{and}\qquad\|\mathcal T\mathbf x\|^2=\mathbf x^*\mathcal T^\top\mathcal T\mathbf x=\mathbf x^*H^2\mathbf x.
\end{equation}

If $\Delta=2$, then every block in \eqref{eq:blocks} has eigenvalues $1$ and $-1$. Hence $H^2=\id$, and therefore $\mathcal T^\top\mathcal T=\id$ by \eqref{eq:identities}, and every eigenvalue of $\mathcal T$ has modulus $1$. The claim follows.

We now assume that $\Delta\geq 3$, and we let $b:=1/(\Delta-1)\in(0,1)$. By Lemma~\ref{lem:blocks}, every eigenvalue of $H$ is either $1$ or of the form $-w$, where $w=1/(\deg v-1)$ for some $v\in V$, and in particular $b\leq w\leq 1$. The polynomial $p(s):=(s-1)(s+b)$ satisfies $p(1)=0$ and
\[
p(-w)=(w+1)(w-b)\geq 0.
\]
Hence, $p$ is nonnegative on the spectrum of $H$, and by the spectral theorem, the matrix
\begin{equation}\label{eq:polynomial}
p(H)=(H-\id)(H+b\id)=H^2-(1-b)H-b\id
\end{equation} is positive semidefinite. Now, let $\mathcal T\mathbf x=t\mathbf x$ with $\mathbf x\neq \mathbf 0$. By \eqref{eq:real}, we have
\[
\mathbf x^*H^2\mathbf x=\|\mathcal T\mathbf x\|^2=|t|^2\|\mathbf x\|^2.
\]
Therefore, applying \eqref{eq:polynomial} to $\mathbf x$ yields
\begin{equation}\label{eq:negative}
(1-b)\,\mathbf x^*H\mathbf x\leq\left(|t|^2-b\right)\|\mathbf x\|^2.
\end{equation}
Consequently, if $|t|<\sqrt b$, then every nonzero vector $\mathbf x$ in the eigenspace of $t$ satisfies $\mathbf x^*H\mathbf x<0$.

We now count these eigenvalues, taking algebraic multiplicity into account. If $\mathcal T\mathbf x=t\mathbf x$, then by \eqref{eq:real},
\[
t\,\mathbf x^*H\mathbf x=\mathbf x^*H\mathcal T\mathbf x=(\mathcal T\mathbf x)^*H\mathbf x=\bar t\,\mathbf x^*H\mathbf x,\qquad\text{that is,}\qquad(t-\bar t)\,\mathbf x^*H\mathbf x=0.
\]
By \eqref{eq:negative}, every eigenvalue $t$ with $|t|<\sqrt b$ is therefore real. Moreover, if $\mathcal T\mathbf x=t\mathbf x$ and $\mathcal T\mathbf y=s\mathbf y$ for two distinct such eigenvalues, then by \eqref{eq:real},
\[
s\,\mathbf x^*H\mathbf y=\mathbf x^*H\mathcal T\mathbf y=(\mathcal T\mathbf x)^*H\mathbf y=t\,\mathbf x^*H\mathbf y,
\]
which implies that $\mathbf x^*H\mathbf y=0$, since $s\neq t$. Thus, the corresponding eigenspaces are mutually orthogonal with respect to the Hermitian form $(\mathbf x,\mathbf y)\mapsto\mathbf x^*H\mathbf y$.

We next show that these eigenvalues are semisimple. Otherwise, there would be a Jordan chain
\[
(\mathcal T-t\id)\mathbf y=\mathbf x\neq \mathbf 0,\qquad(\mathcal T-t\id)\mathbf x=\mathbf 0.
\]
Since $t$ is real, by \eqref{eq:real} this would imply
\[
\mathbf x^*H\mathbf x=\mathbf x^*H(\mathcal T-t\id)\mathbf y=\bigl((\mathcal T-t\id)\mathbf x\bigr)^*H\mathbf y=0,
\]
contradicting \eqref{eq:negative}.

Let $U$ be the direct sum of the eigenspaces of $\mathcal T$ corresponding to eigenvalues $t$ with $|t|<\sqrt b$. By the above orthogonality and negativity, $H$ is negative definite on $U$, and by semisimplicity, $\dim U$ equals the total algebraic multiplicity of these eigenvalues. A subspace on which $H$ is negative definite has dimension at most $n_-(H)$, since its orthogonal projection onto the negative spectral subspace of $H$ is injective. Therefore, by Lemma~\ref{lem:blocks},
\[
\dim U\leq n_-(H)=\sum_{v\in V}(\deg v-1)=2M-N.
\]
Hence, at least $N$ of the $2M$ eigenvalues of $\mathcal T$ have modulus at least $\sqrt b$, that is,
\[
|\tau_j|\geq\frac{1}{\sqrt{\Delta-1}}\qquad\text{for }j=2M-N+1,\ldots,2M.
\]
This finishes the proof.
\end{proof}


We now prove the sharpness of the constant in Theorem~\ref{thm:AB}.

\begin{proposition}\label{prop:sharpAB}
If $\Delta=2$, then every eigenvalue of $\mathcal T$ has modulus $1$. If $G=K_{d+1}$ with $d\geq 3$, then
\[
|\tau_j|=\frac{1}{\sqrt{\Delta-1}}\qquad\text{for }j=2M-2d,\ldots,2M-1.
\]
In particular, the constant $1/\sqrt{\Delta-1}$ in Theorem~\ref{thm:AB} is optimal for every $\Delta\geq 2$, and for $G=K_{\Delta+1}$ with $\Delta\geq 3$, equality holds for every $j=2M-N+1,\ldots,2M-1$.
\end{proposition}

\begin{proof}
The case $\Delta=2$ was shown at the beginning of the proof of Theorem~\ref{thm:AB}. Now, let $G=K_{d+1}$ with $d\geq 3$, and let $q:=d-1$. Then $G$ is $d$-regular, and its adjacency eigenvalues are $d$, with multiplicity $1$, and $-1$, with multiplicity $d$. Hence, by the factorization of $\det(t\id-\mathcal T)$ for regular graphs in the proof of \cite[Theorem 5.1]{MulasTorres26},
\[
\det(t\id-\mathcal T)=\left(t^2-\frac{1}{q^2}\right)^{M-N}(t-1)\left(t-\frac{1}{q}\right)\left(t^2+\frac{1}{q}t+\frac{1}{q}\right)^{d}.
\]
Therefore, the eigenvalues of $\mathcal T$ are $1$, with multiplicity $1$; $1/q$, with multiplicity $M-N+1$; $-1/q$, with multiplicity $M-N$; and the two roots
\[
t_\pm=\frac{-1\pm i\sqrt{4q-1}}{2q}
\]
of the last quadratic factor, each with multiplicity $d$. Since $|t_\pm|=1/\sqrt q$ and $1/q<1/\sqrt q<1$, the claim follows.
\end{proof}

\begin{remark}\label{rem:comparison}
For regular graphs, Theorem~\ref{thm:AB} also follows from the Ihara--Bass formula. If $G$ is $d$-regular and $q:=d-1$, then, as in the proof of \cite[Theorem 5.1]{MulasTorres26},
\[
\det(t\id-\mathcal T)=\left(t^2-\frac{1}{q^2}\right)^{M-N}\prod_{i=1}^{N}\left(t^2-\frac{\mu_i}{q}t+\frac{1}{q}\right),
\]
where $\mu_1,\ldots,\mu_N$ are the adjacency eigenvalues of $G$. The two roots of each quadratic factor have product $1/q$, therefore at least one of them has modulus at least $1/\sqrt q$, and this gives the $N$ eigenvalues in Theorem~\ref{thm:AB}. This observation also appears in \cite[Section 1]{McKenzie}. Moreover, if $|\mu_i|\leq 2\sqrt q$, then both roots lie on the circle $|t|=1/\sqrt q$. For irregular graphs, however, $\mathcal D$ is not a multiple of the identity, hence the spectra of $\mathcal T=\mathcal D^{-1}\mathcal A$ and of the non-backtracking matrix $\mathcal A^\top$ are not related by a scalar rescaling, and this argument does not apply. In the irregular setting, McKenzie \cite[Theorem 2.2]{McKenzie} proved an Alon--Boppana bound for the non-backtracking matrix of sequences of graphs that converge locally to a unimodular Galton--Watson tree, under a moment condition on the degrees: for every fixed $k$, the $k$-th largest eigenvalue modulus of $\mathcal A^\top$ is asymptotically at least $\sqrt\kappa$, where $\kappa:=\mathbb E[\xi(\xi-1)]/\mathbb E[\xi]$ and $\xi$ is the root-degree distribution of the limiting tree. Theorem~\ref{thm:AB} is of a different nature: it concerns the normalized operator $\mathcal T$, it holds for every finite graph with minimum degree at least $2$, and its threshold depends only on the largest degree, without any local convergence or girth assumptions. In particular, neither result directly implies the other.
\end{remark}

\section{Degree bounds for the spectral gap from 1}\label{section:gap1}

We now recall and prove Theorem~\ref{thm:gap}, which refines the lower bound for $|\tau_1|$ in \eqref{eq:lower-epsilon} and implies the conjectured upper bound in \eqref{eq:conjecture5.3}.

\begin{theorem*}[Theorem~\ref{thm:gap}] 
 The spectral gap from $1$ of $\mathcal{L}$ satisfies
\[
    \min_{v\sim u}
    \frac{1}{\sqrt{(\deg v-1)(\deg u-1)}}
    \leq |\tau_1| \leq
    \max_{v\sim u}
    \frac{1}{\sqrt{(\deg v-1)(\deg u-1)}}.
\]
\end{theorem*}

For the proof of the upper bound in Theorem~\ref{thm:gap}, we adapt the approach announced in~\cite{trureturingNBGap}. In our argument, the key step relies on the signature estimate in~\cite[Lemma~6.1]{MulasTorres26}.

\begin{proof}
Let
\[
\alpha:=\min_{v\sim u}\sqrt{q_vq_u},\qquad\beta:=\max_{v\sim u}\sqrt{q_vq_u}.
\]
We need to show that $1/\beta\leq|\tau_1|\leq 1/\alpha$. By Lemma~\ref{lem:blocks}, no eigenvalue of $H$ is zero, and therefore $H$ is invertible. Since $\mathcal T=PH$ by Lemma~\ref{lem:blocks} and $P^{-1}=P$, it follows that $\mathcal T$ is also invertible, and
\[
\mathcal T^{-1}=H^{-1}P^{-1}=H^{-1}P.
\] 
Since the eigenvalues of $\mathcal T^{-1}$ are the inverses of the eigenvalues of $\mathcal T$, 
\[
\rho(\mathcal T^{-1})=\frac{1}{|\tau_1|},
\]
where $\rho$ denotes the spectral radius, that is, the largest modulus of an eigenvalue. Hence, it suffices to show that
\[
\alpha\leq\rho(\mathcal T^{-1})\leq\beta.
\]

We first compute $H^{-1}$. By Lemma \ref{lem:blocks}, $H^{-1}$ is block diagonal, with one block $H_v^{-1}$ for each $v\in V$. Since $(J_{\deg v})^2=(\deg v)J_{\deg v}$ and $\deg v=q_v+1$, we have
\[
(J_{\deg v}-\id)(J_{\deg v}-q_v\id)=(\deg v-q_v-1)J_{\deg v}+q_v\id=q_v\id.
\]
Hence, by \eqref{eq:blocks},
\[
H_v\,(J_{\deg v}-q_v\id)=\id,
\]
and therefore
\begin{equation}\label{eq:inverse-blocks}
H_v^{-1}=J_{\deg v}-q_v\id.
\end{equation}

Moreover, by \eqref{eq:defQ}, the matrix $Q$ is block diagonal with respect to the same blocks as $H$, with block $q_v\id$ at $v$. Since a multiple of the identity commutes with every matrix, this implies that $Q$ commutes with $H$ and with $H^{-1}$.

We now prove that $\rho(\mathcal T^{-1})\leq\beta$. Since $Q$ is a positive definite diagonal matrix that commutes with $H^{-1}$, and since we have observed that $\mathcal{T}^{-1}=H^{-1}P$, we have that
\[
Q^{-1/2}\mathcal T^{-1}Q^{1/2}=Q^{-1/2}H^{-1}PQ^{1/2}=Q^{-1}H^{-1}Q^{1/2}PQ^{1/2}=(Q^{-1}H^{-1})(Q^{1/2}PQ^{1/2}).
\]
In particular, $\mathcal T^{-1}$ is similar to the product of the two matrices $Q^{-1}H^{-1}$ and $Q^{1/2}PQ^{1/2}$, which we now consider separately. For a matrix $K$, we denote by $\|K\|_2$ its spectral norm and we recall that, if $K$ is real symmetric, then $\|K\|_2$ is the largest modulus of an eigenvalue of $K$.

The matrix $Q^{-1}H^{-1}$ is real symmetric, since $Q$ and $H^{-1}$ are real symmetric and commute. By \eqref{eq:inverse-blocks}, its block at $v$ is
\[
q_v^{-1}H_v^{-1}=q_v^{-1}J_{\deg v}-\id,
\]
which has eigenvalue $\deg v/q_v-1=1/q_v$ on the constant vectors, and eigenvalue $-1$ on their orthogonal complement. Since $q_v\geq 1$, all these eigenvalues have modulus at most $1$, and the eigenvalue $-1$ is attained. Therefore, $\|Q^{-1}H^{-1}\|_2=1$.

The matrix $Q^{1/2}PQ^{1/2}$ reverses each oriented edge with weight $\sqrt{q_vq_u}$, that is,
\[
(Q^{1/2}PQ^{1/2}f)(v,u)=\sqrt{q_v}\,(PQ^{1/2}f)(v,u)=\sqrt{q_v}\,(Q^{1/2}f)(u,v)=\sqrt{q_vq_u}\,f(u,v)
\]
for every $(v,u)\in\mathcal V$. Hence, after grouping the two orientations of each edge, it is block diagonal with blocks
\[
\begin{pmatrix}0&\sqrt{q_vq_u}\\ \sqrt{q_vq_u}&0\end{pmatrix},\qquad\{v,u\}\in E,
\]
whose eigenvalues are $\pm\sqrt{q_vq_u}$. Therefore, $\|Q^{1/2}PQ^{1/2}\|_2=\beta$. Since the spectral radius is invariant under similarity and is bounded by any operator norm, and since operator norms are submultiplicative, we obtain that
\[
\rho(\mathcal T^{-1})=\rho\bigl((Q^{-1}H^{-1})(Q^{1/2}PQ^{1/2})\bigr)\leq\|Q^{-1}H^{-1}\|_2\,\|Q^{1/2}PQ^{1/2}\|_2=\beta.
\]

This proves that $\rho(\mathcal T^{-1})\leq\beta$, and therefore it remains to prove that $\rho(\mathcal T^{-1})\geq\alpha$. Since every vertex has degree at least $2$, we have $2M=\sum_{v\in V}\deg v\geq 2N$, that is, $M\geq N$. If $M=N$, then every vertex has degree $2$. In this case, $\alpha=\beta=1$, and every eigenvalue of $\mathcal T$ has modulus $1$, as shown in the proof of Theorem~\ref{thm:AB}. Hence, we may assume that $M>N$. Consider the subspace
\[
W:=\Bigl\{f\in\mathbb C^{2M}:\sum_{u\sim v}f(v,u)=0\text{ for every }v\in V\Bigr\}.
\] 

The condition at $v$ only involves the values of $f$ on the oriented edges with initial vertex $v$, and these sets of oriented edges are disjoint for different vertices. On these $\deg v$ oriented edges, the condition requires that the values of $f$ sum to zero. Hence, all values but one can be chosen freely, and the remaining value is then determined. Therefore,
\[
\dim W=\sum_{v\in V}(\deg v-1)=2M-N.
\]
Moreover, by \eqref{eq:inverse-blocks}, every $f\in W$ satisfies
\[
(H^{-1}f)(v,u)=\sum_{w\sim v}f(v,w)-q_v\,f(v,u)=-q_v\,f(v,u)\qquad\text{for every }(v,u)\in\mathcal V,
\]
that is, $H^{-1}f=-Qf$.

Now, after grouping the two orientations of each edge, the matrix $Q+\alpha P$ is block diagonal with blocks
\[
\begin{pmatrix}q_v&\alpha\\ \alpha&q_u\end{pmatrix},\qquad\{v,u\}\in E.
\]
Each block is positive semidefinite, since its diagonal entries are positive and its determinant is $q_vq_u-\alpha^2\geq 0$, by definition of $\alpha$. Hence, $Q+\alpha P$ is positive semidefinite, and for every $f\in W$, since $H^{-1}f=-Qf$, we have that
\begin{equation}\label{eq:gap-nonpositive}
f^*(H^{-1}-\alpha P)f=f^*H^{-1}f-\alpha\,f^*Pf=-f^*Qf-\alpha\,f^*Pf=-f^*(Q+\alpha P)f\leq 0.
\end{equation}

Now, let $X:=\mathcal T^{-1}-\alpha\id$. If $X$ is singular, then there exists $\mathbf y\neq\mathbf 0$ such that $X\mathbf y=\mathbf 0$, that is, $\mathcal T^{-1}\mathbf y=\alpha\mathbf y$. Hence, $\alpha$ is an eigenvalue of $\mathcal T^{-1}$, and since $\alpha>0$, it follows that $\rho(\mathcal T^{-1})\geq\alpha$. Hence, we may assume that $X$ is invertible. Since $\mathcal T^{-1}=H^{-1}P$, as shown above, and $P^2=\id$, we have 
\[
XP=H^{-1}-\alpha P\qquad\text{and}\qquad PX=P(H^{-1}-\alpha P)P.
\]
In particular, $XP$ is invertible, as a product of invertible matrices, and $PX$ is real symmetric, since $H^{-1}$ and $P$ are real symmetric. Since $(PX)^\top=X^\top P^\top=X^\top P$, this implies that $X^\top P=PX$, that is, $X$ is $P$-self-adjoint. Moreover, since $P$ is invertible and $P^\top=P$, we have \[ PX=P^\top(H^{-1}-\alpha P)P, \] that is, the matrices $PX$ and $H^{-1}-\alpha P$ are congruent. By Sylvester's law of inertia, they have the same numbers of positive and negative eigenvalues. 

We now show that $H^{-1}-\alpha P$ has at least $2M-N$ negative eigenvalues. Since we have observed that the matrix $H^{-1}-\alpha P$ is invertible, all its eigenvalues are nonzero, and $\mathbb C^{2M}$ is the orthogonal direct sum of its positive and negative spectral subspaces. If $f\in W$ belongs to the positive spectral subspace, then $f^*(H^{-1}-\alpha P)f>0$ unless $f=0$, and by \eqref{eq:gap-nonpositive}, it follows that $f=0$. Hence, the orthogonal projection of $W$ onto the negative spectral subspace is injective, and therefore the negative spectral subspace has dimension at least $\dim W=2M-N$. By the above, the same holds for $PX$, that is, 
$$n_-(PX)\geq 2M-N\quad \text{and}\quad n_+(PX)=2M-n_-(PX)\leq N.$$ Therefore,
\[
\operatorname{sig}(PX)=n_+(PX)-n_-(PX)\leq N-(2M-N)=2N-2M<0.
\]
Moreover, $\operatorname{sig}(P)=0$, since $P$ has $M$ positive and $M$ negative eigenvalues. Applying \cite[Lemma~6.1]{MulasTorres26} to the invertible, $P$-self-adjoint matrix $X$, we obtain
\[
n_>(X)\geq\frac{|\operatorname{sig}(P)+\operatorname{sig}(PX)|}{2}=\frac{|\operatorname{sig}(PX)|}{2}\geq M-N>0.
\]
Hence, $X$ has a positive real eigenvalue $\lambda$, and $\alpha+\lambda>\alpha$ is a real eigenvalue of $\mathcal T^{-1}$. In particular, $\rho(\mathcal T^{-1})\geq\alpha$. This proves the claim.
\end{proof}
\section{Subgraph signatures}\label{section:subgraphs}

In \cite[Theorem 5.4]{JMT2023}, it is shown that a chordless cycle whose vertices all have the same degree $d$ in $G$ produces the eigenvalue $1-1/(d-1)$ of $\mathcal L$, as well as the eigenvalue $1+1/(d-1)$ when the cycle has even length. In this section, we extend this result to subgraphs along whose edges $\{v,u\}$ the product $(\deg v-1)(\deg u-1)$ is constant (Theorem~\ref{thm:subgraph}). The resulting multiplicity bounds only depend on the numbers of vertices, edges, connected components and bipartite connected components of the subgraph. Our construction of eigenfunctions is a weighted version of the one in \cite{TorresUnitary}, where the multiplicities of the unitary eigenvalues $1$ and $-1$ of the non-backtracking matrix are computed in terms of the same quantities. We then use the eigenfunctions constructed in the proof of Theorem~\ref{thm:subgraph} to characterize equality in the lower bound of Theorem~\ref{thm:gap}.

Throughout, all degrees are taken in $G$, also when we consider a subgraph of $G$.

\subsection{Eigenvalues from subgraphs}\label{subsection:subgraphs}

\begin{theorem}\label{thm:subgraph}
Let $\hat G=(\hat V,\hat E)$ be a subgraph of $G$, and assume that there exists $s>0$ such that
\begin{equation}\label{eq:product}
q_vq_u=s^2\qquad\text{for every }\{v,u\}\in\hat E.
\end{equation}
Let $\hat N:=|\hat V|$ and $\hat M:=|\hat E|$, and let $\hat c$ and $\hat b$ be the numbers of connected components and of bipartite connected components of $\hat G$, respectively, where isolated vertices count as bipartite components. Then, the following hold.
\begin{enumerate}[label=(\roman*)]
\item\label{item:mult-minus} If $\hat M-\hat N+\hat c>0$, then 
\[
1-\frac1s=1-\frac{1}{\sqrt{(\deg v-1)(\deg u-1)}},\qquad\text{for any }\{v,u\}\in\hat E,
\]
is an eigenvalue of $\mathcal L$ with geometric multiplicity at least $\hat M-\hat N+\hat c$.
\item\label{item:mult-plus} If $\hat M-\hat N+\hat b>0$, then 
\[
1+\frac1s=1+\frac{1}{\sqrt{(\deg v-1)(\deg u-1)}},\qquad\text{for any }\{v,u\}\in\hat E,
\]
is an eigenvalue of $\mathcal L$ with geometric multiplicity at least $\hat M-\hat N+\hat b$.
\end{enumerate}
Moreover, the corresponding eigenfunctions can be chosen to vanish outside the oriented edges of $\hat G$.
\end{theorem}

In Theorem~\ref{thm:subgraph}, the subgraph $\hat G$ does not need to be induced: edges of $G$ between vertices of $\hat V$ do not need to be in $\hat E$. Moreover, since the geometric multiplicity of an eigenvalue is at most its algebraic multiplicity, the bounds in Theorem~\ref{thm:subgraph} also hold for the algebraic multiplicities.

\begin{proof} We first describe a construction that we use for both bounds. Let $a$ be a real-valued function on the oriented edges of $\hat G$ such that
\begin{equation}\label{eq:vertex-sum}
\sum_{u\,:\,\{v,u\}\in\hat E}a(v,u)=0\qquad\text{for every }v\in\hat V,
\end{equation}
and extend $a$ by zero to all other oriented edges of $G$. Then, 
\begin{equation}\label{eq:vertex-sum2}
\sum_{u\,:\,\{v,u\}\in E}a(v,u)=0\qquad\text{for every }v\in V.
\end{equation}
Let also
\begin{equation}\label{eq:rescaling}
f(v,u):=\sqrt{q_v}\,a(v,u)\qquad\text{for every }(v,u)\in\mathcal V.
\end{equation}
By \eqref{eq:Tf} and \eqref{eq:vertex-sum2}, for every $(v,u)\in\mathcal V$ we have
\[
(\mathcal Tf)(v,u)=\frac{1}{q_u}\sum_{\substack{w\sim u\\ w\neq v}}f(u,w)=\frac{1}{\sqrt{q_u}}\sum_{\substack{w\sim u\\ w\neq v}}a(u,w)=-\frac{a(u,v)}{\sqrt{q_u}}.
\]
If $a$ is antisymmetric, that is, $a(u,v)=-a(v,u)$ for every $(v,u)\in\mathcal V$, then by \eqref{eq:product}, for every oriented edge $(v,u)$ of $\hat G$,
\[
(\mathcal Tf)(v,u)=-\frac{a(u,v)}{\sqrt{q_u}}=\frac{a(v,u)}{\sqrt{q_u}}=\frac{\sqrt{q_v}\,a(v,u)}{\sqrt{q_vq_u}}=\frac1s\,f(v,u).
\]
The same identity holds on the oriented edges outside $\hat G$, since both sides vanish there. Hence, $\mathcal Tf=f/s$, that is, $\mathcal Lf=(1-1/s)f$. In particular, if $a\neq \mathbf{0}$, then $1-1/s$ is an eigenvalue of $\mathcal L$, and $f$ is a corresponding eigenfunction. Similarly, if $a$ is symmetric, that is, $a(u,v)=a(v,u)$ for every $(v,u)\in\mathcal V$, then $\mathcal Tf=-f/s$, that is, $\mathcal Lf=(1+1/s)f$. Moreover, since $q_v>0$ for every $v\in V$, the map $a\mapsto f$ defined by \eqref{eq:rescaling} is linear and injective, and therefore it maps linearly independent functions to linearly independent functions. Hence, to prove the theorem, it suffices to construct $\hat M-\hat N+\hat c$ linearly independent antisymmetric functions and $\hat M-\hat N+\hat b$ linearly independent symmetric functions satisfying \eqref{eq:vertex-sum}.

To prove~\ref{item:mult-minus}, we fix a spanning forest of $\hat G$. It contains $\hat N-\hat c$ edges, and each of the remaining $\hat M-\hat N+\hat c$ edges of $\hat G$ forms a cycle together with the unique path between its endpoints in the forest. For each such cycle, we assign the value $1$ to its oriented edges in one cyclic direction, the value $-1$ to their inverses, and the value $0$ to all other oriented edges of $\hat G$. This defines an antisymmetric function satisfying \eqref{eq:vertex-sum}. Moreover, for each edge $e\in\hat E$ outside the forest, the cycle associated with $e$ is the only one of these cycles that contains $e$. Hence, the corresponding function is nonzero on the two orientations of $e$, while all the other functions vanish there. Therefore, the resulting $\hat M-\hat N+\hat c$ functions are linearly independent, and this proves~\ref{item:mult-minus}.

To prove \ref{item:mult-plus}, we assign a real number $h_e$ to each edge $e\in\hat E$, and we let $$a(v,u)=a(u,v):=h_{\{v,u\}}.$$ Then, $a$ is symmetric, and \eqref{eq:vertex-sum} becomes
\[
\sum_{e\in\hat E\,:\,v\in e}h_e=0\qquad\text{for every }v\in\hat V.
\]
Let $C$ be the $\hat N\times\hat M$ unsigned incidence matrix of $\hat G$, whose $(v,e)$-entry is $1$ if $v\in e$, and $0$ otherwise, and let $\mathbf h:=(h_e)_{e\in\hat E}\in\mathbb R^{\hat M}$. Then, the condition above can be written as $C\mathbf h=\mathbf 0$. Hence, the symmetric functions satisfying \eqref{eq:vertex-sum} correspond to the vectors in $\ker C$. To compute its dimension, observe that, for $\mathbf z\in\mathbb R^{\hat N}$ and $e=\{v,u\}\in\hat E$, we have $(C^\top\mathbf z)_e=z_v+z_u$. Hence, $C^\top\mathbf z=\mathbf 0$ if and only if
\[
z_v+z_u=0\qquad\text{for every }\{v,u\}\in\hat E.
\]
On a bipartite connected component, the solutions are constant on each of the two parts, with opposite values on the two parts, and they form a one-dimensional space. An isolated vertex also contributes one dimension. On a non-bipartite connected component, an odd cycle forces all values to be zero. Hence, $\dim\ker C^\top=\hat b$. Since $C$ and $C^\top$ have the same rank, the rank--nullity Theorem implies that $\operatorname{rank}C=\hat N-\hat b$ and
\[
\dim\ker C=\hat M-\hat N+\hat b.
\]
This proves \ref{item:mult-plus}.
\end{proof}

If $\hat G$ is a cycle, then $\hat M=\hat N$ and $\hat c=1$, while $\hat b=1$ if and only if the cycle has even length. Therefore, Theorem~\ref{thm:subgraph} always gives the eigenvalue $1-1/s$, as well as the eigenvalue $1+1/s$ when the cycle has even length. If all vertices of the cycle have degree $d$ in $G$, then $s=d-1$, and we recover the eigenfunction construction in \cite[Theorem 5.4]{JMT2023}, without assuming that the cycle is chordless. Moreover, the product condition in \eqref{eq:product} allows even cycles whose degrees alternate between two values. Other cycle configurations with non-constant degrees are treated in \cite[Theorems 5.5--5.6]{JMT2023}.

\begin{example}\label{ex:K4}
Let $\hat G=G=K_4$. Then, $s=2$, $\hat N=4$, $\hat M=6$, $\hat c=1$ and $\hat b=0$. Hence, Theorem~\ref{thm:subgraph} gives the eigenvalues $1/2$ and $3/2$ of $\mathcal L$, with geometric multiplicities at least $3$ and $2$, respectively. In particular, a non-bipartite subgraph can produce the eigenvalue $1+1/s$. 
\end{example}

\subsection{Equality in the degree bounds}\label{subsection:equality}

We now characterize the graphs for which the lower bound in Theorem~\ref{thm:gap} is attained, using the eigenfunctions constructed in the proof of Theorem~\ref{thm:subgraph}.

\begin{proposition}\label{prop:equality}
Let $\beta:=\max_{v\sim u}\sqrt{q_vq_u}$, and let $G_\beta$ be the subgraph of $G$ that has vertex set $V$ and edge set
\[
E_\beta:=\bigl\{\{v,u\}\in E:q_vq_u=\beta^2\bigr\}.
\]
Then,
\[
|\tau_1|=\frac1\beta\qquad\Longleftrightarrow\qquad G_\beta\text{ contains a cycle}.
\]
\end{proposition}

Since the lower bound in Theorem~\ref{thm:gap} is $|\tau_1|\geq 1/\beta$, Proposition~\ref{prop:equality} characterizes the graphs for which this bound is attained.

\begin{proof} Assume first that $G_\beta$ contains a cycle. By applying Theorem~\ref{thm:subgraph} to this cycle with $s=\beta$, we obtain that $1/\beta$ is an eigenvalue of $\mathcal T$. Hence, $|\tau_1|\leq 1/\beta$, and since $|\tau_1|\geq 1/\beta$ by Theorem~\ref{thm:gap}, equality holds.

Conversely, assume that $|\tau_1|=1/\beta$, and let $\Omega$ be the $2M\times 2M$ diagonal matrix with diagonal entries \[
\Omega_{(v,u),(v,u)}:=\frac{1}{\sqrt{q_vq_u}}\qquad\text{for every }(v,u)\in\mathcal V.
\] Then, by definition of $\mathcal T$ and by the definition of $Q$ in \eqref{eq:defQ},
\begin{equation}\label{eq:similarity-Omega}
Q^{-1/2}\mathcal TQ^{1/2}=\Omega\mathcal A.
\end{equation} In fact, both sides vanish outside the entries indexed by $(v,u),(u,w)\in\mathcal V$ with $w\neq v$, and at such entries both sides are equal to \[ \frac{1}{\sqrt{q_v}}\cdot\frac{1}{q_u}\cdot\sqrt{q_u}=\frac{1}{\sqrt{q_vq_u}}. \]

Moreover, every diagonal entry of $\Omega$ is at least $1/\beta$, with equality precisely on the oriented edges of $G_\beta$. This implies that, for every $\mathbf y\in\mathbb C^{2M}$,
\begin{equation}\label{eq:Omega-norm}
\|\Omega\mathbf y\|^2=\sum_{e\in\mathcal V}\bigl(\Omega_{e,e}\bigr)^2|y_e|^2\geq\frac{1}{\beta^2}\sum_{e\in\mathcal V}|y_e|^2=\frac{1}{\beta^2}\|\mathbf y\|^2,
\end{equation}
with equality if and only if $y_e=0$ for every oriented edge $e$ outside $G_\beta$. We also have 
\begin{equation}\label{eq:A-norm}
\|\mathcal A\mathbf x\|\geq\|\mathbf x\|\qquad\text{for every }\mathbf x\in\mathbb C^{2M}.
\end{equation}
In fact, in the proof of \cite[Theorem 4.1]{JMT2023}, it is shown that $\mathcal A$ is invertible and that the spectral norm of $\mathcal A^{-1}$ is $\|\mathcal A^{-1}\|_2=1$. Hence, for every $\mathbf x\in\mathbb C^{2M}$,
\[
\|\mathbf x\|=\|\mathcal A^{-1}\mathcal A\mathbf x\|\leq\|\mathcal A^{-1}\|_2\,\|\mathcal A\mathbf x\|=\|\mathcal A\mathbf x\|.
\]

Now, let $\mathbf w\neq\mathbf 0$ be an eigenvector of $\mathcal T$ with eigenvalue $\tau_1$, and let $\mathbf x:=Q^{-1/2}\mathbf w$. Then, $\mathbf x\neq\mathbf 0$, since $Q^{-1/2}$ is invertible, and by \eqref{eq:similarity-Omega},
\begin{equation}\label{eq:eigenvector-Omega}
\Omega\mathcal A\mathbf x=Q^{-1/2}\mathcal TQ^{1/2}Q^{-1/2}\mathbf w=Q^{-1/2}\mathcal T\mathbf w=\tau_1Q^{-1/2}\mathbf w=\tau_1\mathbf x.
\end{equation}   

Together with \eqref{eq:Omega-norm}, \eqref{eq:A-norm} and the assumption that $|\tau_1|=1/\beta$, this implies that
\[
\frac1\beta\|\mathbf x\|=\|\tau_1\mathbf x\|=\|\Omega\mathcal A\mathbf x\|\geq\frac1\beta\|\mathcal A\mathbf x\|\geq\frac1\beta\|\mathbf x\|.
\]
Therefore, equality holds throughout, and in particular, by the equality condition in \eqref{eq:Omega-norm} applied to $\mathbf y=\mathcal A\mathbf x$, the vector $\mathcal A\mathbf x$ vanishes outside the oriented edges of $G_\beta$. Since $\tau_1\neq 0$ and $\mathbf x=\tau_1^{-1}\Omega\mathcal A\mathbf x$ by \eqref{eq:eigenvector-Omega}, and since $\Omega$ is diagonal, this implies that the vector $\mathbf x$ also vanishes outside the oriented edges of $G_\beta$.
 
Now, let $\mathbf x_\beta$ be the restriction of $\mathbf x$ to the oriented edges of $G_\beta$, and let $\mathcal A_\beta$ be the adjacency matrix of the non-backtracking graph of $G_\beta$. For every oriented edge $e$ of $G_\beta$, we have $\Omega_{e,e}=1/\beta$. Moreover, since $\mathbf x$ vanishes outside the oriented edges of $G_\beta$, we have $(\mathcal A\mathbf x)(e)=(\mathcal A_\beta\mathbf x_\beta)(e)$, because the oriented edges of $G_\beta$ that $e$ points to in $\mathcal{NB}(G)$ are precisely those that $e$ points to in the non-backtracking graph of $G_\beta$. Hence, restricting \eqref{eq:eigenvector-Omega} to the oriented edges of $G_\beta$ gives 
\[
\mathcal A_\beta\mathbf x_\beta=\beta\tau_1\mathbf x_\beta.
\] 
Since $\mathbf x\neq\mathbf 0$ and $\mathbf x$ vanishes outside the oriented edges of $G_\beta$, we have that $\mathbf x_\beta\neq\mathbf 0$. Hence, $\beta\tau_1$ is an eigenvalue of $\mathcal A_\beta$, and it is nonzero, since $|\beta\tau_1|=1$. Now, assume by contradiction that $G_\beta$ contains no cycles, that is, it is a forest. Then, a non-backtracking walk in $G_\beta$ cannot visit the same vertex twice. Therefore, every non-backtracking walk in $G_\beta$ has length at most $N-1$. Since, for every $k\in\mathbb N$, the entries of $\mathcal A_\beta^k$ count the non-backtracking walks in $G_\beta$ with $k+1$ edges, this implies that $\mathcal A_\beta^k=0$ for $k\geq N-1$, and therefore $\mathcal A_\beta$ is nilpotent. In particular, all its eigenvalues are zero, which is a contradiction. Therefore, $G_\beta$ contains a cycle.\end{proof}

As a consequence of Proposition \ref{prop:equality}, we obtain a characterization of equality in \eqref{eq:lower-epsilon}. This completes the discussion in \cite[Section 4]{JMT2023}, where it was observed that regular graphs are not the only graphs attaining this bound.

\begin{corollary}\label{cor:equality-Delta}
Let $V_\Delta:=\{v\in V:\deg v=\Delta\}$. Then,
\[
|\tau_1|=\frac{1}{\Delta-1}\qquad\Longleftrightarrow\qquad G[V_\Delta]\text{ contains a cycle}.
\]
\end{corollary}

\begin{proof}
If $G[V_\Delta]$ contains a cycle, then $\beta=\Delta-1$, and this cycle is contained in $G_\beta$. Hence, by Proposition~\ref{prop:equality}, $$|\tau_1|=\frac{1}{\beta}=\frac{1}{\Delta-1}.$$ Conversely, assume that $|\tau_1|=1/(\Delta-1)$. Since $\beta\leq\Delta-1$, Theorem~\ref{thm:gap} gives
\[
\frac{1}{\Delta-1}=|\tau_1|\geq\frac1\beta\geq\frac{1}{\Delta-1}.
\]
Hence, $\beta=\Delta-1$, and by Proposition~\ref{prop:equality}, $G_\beta$ contains a cycle. Since $q_vq_u=(\Delta-1)^2$ if and only if both $v$ and $u$ have degree $\Delta$, this cycle is contained in $G[V_\Delta]$.
\end{proof}

Note that, if $q_vq_u=s^2$ for every edge of $G$, then the two bounds in Theorem~\ref{thm:gap} coincide, and $|\tau_1|=1/s$. This is the case for regular graphs, and for bipartite graphs whose vertices have constant degree on each of the two parts.

\begin{example}\label{ex:K23}
Let $G=K_{2,3}$. The two vertices in the part of size $2$ have degree $3$, while the three vertices in the part of size $3$ have degree $2$. Hence, $q_vq_u=2$ for every edge, and Theorem~\ref{thm:gap} gives $|\tau_1|=1/\sqrt2$. Moreover, Theorem~\ref{thm:subgraph} with $\hat G=G$, $\hat N=5$, $\hat M=6$ and $\hat c=\hat b=1$ shows that $1-1/\sqrt2$ and $1+1/\sqrt2$ are eigenvalues of $\mathcal L$, each with geometric multiplicity at least $2$. 
\end{example}

\begin{remark}\label{rem:no-symmetry}
The direct analogue of Corollary~\ref{cor:equality-Delta} for the upper bound in \eqref{eq:conjecture5.3} does not hold. Indeed, a cycle through vertices of degree $\delta$ produces the eigenvalue $1/(\delta-1)$ of $\mathcal T$, but another eigenvalue may have smaller modulus. For instance, let $G$ be the graph obtained from $K_4$ on the vertices $a,b,c,d$ and a disjoint triangle on the vertices $x,y,z$ by adding the edges $\{a,x\}$, $\{b,y\}$ and $\{c,z\}$. Then, $a$, $b$ and $c$ have degree $4$, while $d$, $x$, $y$ and $z$ have degree $3$. The triangle on $x,y,z$ produces the eigenvalue $1/2$ of $\mathcal T$, while the triangle on $a,b,c$ produces the eigenvalue $1/3$. Since $\Delta=4$, together with \eqref{eq:lower-epsilon} this gives
\[
|\tau_1|=\frac13<\frac12=\frac{1}{\delta-1},
\]
despite the presence of a cycle through vertices of degree $\delta$.
\end{remark}

\begin{remark}\label{rem:JMT-multiplicity}
The multiplicity statement in \cite[Theorem 5.4]{JMT2023} requires a small correction. There, the geometric multiplicity of $1-1/(d-1)$ is bounded from below by the number of simple chordless cycles in $G$ whose vertices all have degree $d$, and the geometric multiplicity of $1+1/(d-1)$ by the number of such cycles of even length. However, the eigenfunctions associated with distinct cycles need not be linearly independent. For instance, $K_4$ contains four such cycles with $d=3$, while the eigenvalue $1/2$ of $\mathcal L$ has geometric multiplicity $3$. Similarly, $K_{3,3}$ contains nine such cycles of even length with $d=3$, while the eigenvalue $3/2$ of $\mathcal L$ has geometric multiplicity $4$. The bounds hold if the cycles are pairwise edge-disjoint, since in this case the associated eigenfunctions have disjoint supports, and more generally if the number of cycles is replaced by the maximum number of such cycles whose associated eigenfunctions are linearly independent. Better lower bounds are given by Theorem~\ref{thm:subgraph}, applied to the union of all such cycles. The existence of the eigenvalues $1\pm1/(d-1)$ in \cite[Theorem 5.4]{JMT2023} is not affected.
\end{remark}

\section*{Declaration of AI assistance}
ChatGPT (OpenAI) and Claude (Anthropic) assisted with literature checking, the development and checking of some mathematical arguments, revision of the exposition, LaTeX editing, drafting figures, and preparation of computational checks. The authors are responsible for the mathematical content and the final manuscript.

\section*{Funding}
Aida Abiad is supported by the Dutch Research Council (NWO) through the grant VI.Vidi.213.085 (Grant ID: \url{https://doi.org/10.61686/CSWNV56135 }). This research was carried out during her visit to the Simons Institute for the Theory of Computing, University of California, Berkeley. 

Raffaella Mulas is supported by the Dutch Research Council (NWO) through the grant VI.Veni.232.002 (Grant ID: \url{https://doi.org/10.61686/NLUFV33835}).

\printbibliography[heading=bibintoc]

\end{document}